\documentclass[oneside,10pt,reqno]{amsart}
\usepackage{amssymb,amsmath,amsthm,bbm,enumerate,mdwlist,url,multirow,hyperref,amsthm,paralist,stmaryrd,mathrsfs}
\usepackage[pdftex]{graphicx}
\usepackage[shortlabels]{enumitem}
\allowdisplaybreaks

\usepackage{scalerel}
\usepackage{stackengine,wasysym}

\def\HH{\mathcal{H}}
\def\PP{\mathbb{P}}
\def\QQ{\mathbb{Q}}
\def\dd{\mathrm{d}}

\def\GG{\mathcal{G}}

\def\WW{\mathbb{W}}
\def\FF{\mathcal{F}}
\def\LLL{\mathrm{L}}
\def\leb{\mathscr{L}}

\theoremstyle{definition}
\newtheorem{definition}{Definition}
\theoremstyle{theorem}
\newtheorem{proposition}[definition]{Proposition}

\newtheorem{theorem}[definition]{Theorem}
\newtheorem{corollary}[definition]{Corollary}

\numberwithin{equation}{section}
\numberwithin{definition}{section}
\theoremstyle{remark}
\newtheorem{remark}[definition]{Remark}

\newtheorem{example}[definition]{Example}

\makeatletter
\@namedef{subjclassname@2020}{%
  \textup{2020} Mathematics Subject Classification}
\makeatother
\begin{document}
\title{Can L\'evy processes be embedded into Brownian motion without extra randomness?}
\author{Matija Vidmar}
\address{Department of Mathematics, Faculty of Mathematics and Physics, University of Ljubljana, Slovenia}
\email{matija.vidmar@fmf.uni-lj.si}

\author{Jon Warren}
\address{Department of Statistics, University of Warwick, United Kingdom}
\email{j.warren@warwick.ac.uk}

\begin{abstract}
We introduce the notion of a regenerative time change of a Brownian motion $B$ in a given filtration. Any  regenerative time change of $B$ embeds some L\'evy process into $B$, but, excepting  multiples of Brownian motion, no  L\'evy process  having a non-zero Brownian component can be embedded into $B$ by a regenerative time change measurable with respect to $B$.
\end{abstract}

\thanks{MV acknowledges funding from the Slovenian Research and Innovation Agency (ARIS) under programme No. P1-0448.}



\date{\today}
\maketitle
\vspace{-0.25cm}
\section{Introduction}
\subsection{Motivation and main result} Monroe \cite[Theorem~2]{monroe} has shown that any semimartingale $Y$ can be embedded into Brownian motion: there exist a probability space equipped with a filtration $\FF$, an $\FF$-Brownian motion $B$, and an increasing family $\tau$ of $\FF$-stopping times, such that  $B_\tau$ has the same law as $Y$. The filtration $\FF$ in this existence result is not necessarily generated by $B$, which leads naturally to the question of when embedding families $\tau$ of stopping times exist that do not use extra randomisation beyond the Brownian motion $B$ itself.

If the target semimartingale $Y$ is a L\'evy process then Monroe’s construction involves embedding random walks and passing to a limit. These random walk embeddings are obtained by repeatedly embedding the one step distribution of the walk, and consequently the embedding of the L\'evy process $Y$ possesses a natural regenerative property (closely related to the notion of wide sense subordination of convolution semigroups of Simon \cite[Definition~2]{simon}) that we formalise below. The main finding of this paper, Theorem~\ref{thm:main}, is that,  within  the class of embeddings with this regenerative property, a L\'evy process with a non-trivial Brownian component  cannot be embedded  in Brownian motion \emph{without extra randomness} unless it is a constant multiple of Brownian motion. 

This result first suggested itself to us when we tried to identify  Monroe's embedding of a Brownian motion  with a non-zero drift into (driftless) Brownian motion. Indeed, at first sight, it is perplexing that this is possible, even allowing extra randomness. Suppose $X$ is  a (reflecting) sticky Brownian motion, that is, $X$ solves the SDE
\begin{equation}
\dd X_t=\mathbbm{1}_{\{X_t> 0\}}\dd B_t+c\mathbbm{1}_{\{X_t=0\}}\dd t,\quad X_0=0,\label{sde-system'}
\end{equation}
for  a Brownian motion $B$ in a filtration $\FF$ and  a continuous $\FF$-adapted, automatically (a.s.) nonnegative, process $X$, $c\in (0,\infty)$ being the stickiness parameter \cite{chitashvili1989nonexistence,SPS_1997__31__1_0,Warren1999}. It is known that $A:=(\int_0^t \mathbbm{1}_{\{X_s=0\}}\dd s)_{t\in [0,\infty)}$, which evidently is continuous and increases immediately, satisfies also $A_\infty=\infty$ (a.s.). Then let $\tau$ be the right-continuous inverse of $A$. By L\'evy's characterization theorem  $W:=(\int_0^{\tau_u}\mathbbm{1}_{\{X_s=  0\}}\dd B_s)_{u\in [0,\infty)}$ is a Brownian motion, whence the embedded process 
\begin{equation}\label{eq:embeded-intro}
B_\tau=(B-X)_\tau=(\mathbbm{1}_{\{X=  0\}}\cdot B-cA)_\tau=W-cA_\tau=(W_u-cu)_{u\in [0,\infty)}
\end{equation} is indeed a Brownian motion with drift $-c$. But it is known  that  \eqref{sde-system'} does not admit a strong solution, moreover $\{X=0\}$ is not $B$-measurable \cite[Theorem~1]{SPS_1997__31__1_0},  and the  embedding \eqref{eq:embeded-intro} must therefore use extra randomness! 

In order to prove  Theorem~\ref{thm:main} we show that any regenerative embedding $\tau$ in the natural filtration of a Brownian motion, being always a subordinator, is either a pure drift or has zero drift. That $\tau$ is a subordinator is an easy consequence of the regenerative property. Setting aside the trivial case of a pure drift, we show in Proposition~\ref{proposition:must-have-tero-drift} that the drift of $\tau$ must be zero by way of a coupling approach inspired by the technique of joint immersions \cite[Section~2]{Tsirelson1997} \cite[pp.~267-270]{EmerySchachermayer2001} used to prove that filtrations are not Brownian, leveraging a separation property \cite[Section~3]{Beghdadi1999} of Gaussianly generated $\sigma$-fields. 

The question now  becomes as to whether or not  all (or perhaps rather, which) L\'evy processes having no Brownian component admit an embedding into a Brownian motion $B$ through a regenerative time change measurable with respect to $B$. We do not have a conjecture either way at this stage.  We know of  two broad strategies for constructing an embedding.  We could adapt Monroe’s construction by taking the limit of random walks but using (Skorokhod-type \cite{Obloj2004}) embeddings for the random walk steps which  involve no extra randomness. We consider this type of construction  briefly in Section~\ref{section:comments}.  Alternatively,  we could replace the sticky Brownian motion SDE \eqref{sde-system'} by an SDE which has a strong solution. Then defining $\tau$ as the inverse local time of the solution at zero does give an embedding that is measurable with respect to $B$. We give some examples of this type of construction at the end of Section~\ref{section:regenerative}.  It seems both of these approaches are worth studying further.

\subsection{Notation and conventions}
All probabilities are assumed to be complete.  We write expectations as $\mathbb{P}[Z]:=\mathbb{E}_\PP[Z]$, similarly $\PP[Z\vert\GG]:=\mathbb{E}_\PP[Z\vert \GG]$. The term natural filtration of a process means the usual augmentation of its natural filtration. By a Brownian motion without further qualification we always mean a one-dimensional one, vanishing at zero. A Brownian motion $B$ is said to be so \emph{in} a given filtration $\FF$ if $B$ is adapted to $\FF$ and has independent increments in $\FF$. We denote by $\mathbb{W}$ the Wiener measure on the canonical space of continuous real paths vanishing at zero. 

We adhere to the conventions $\sup\emptyset:=0$ and $\inf\emptyset:=\infty$. $\leb$ is Lebesgue measure on $[0,\infty)$.   The symbol $\uparrow$ (resp. $\uparrow\uparrow$) means nondecreasing (resp. strictly increasing); analogously we interpret $\downarrow$, $\downarrow\downarrow$.  The French acronym  c\`ad stands for right-continuous. For a $\uparrow$ c\`ad $\tau:[0,\infty)\to [0,\infty]$ its right-continuous inverse $\tau^\leftarrow$ is given by $$\tau^\leftarrow_t:=\inf\{u\in [0,\infty):\tau_u>t\},\quad t\in [0,\infty),$$ and we will also interpret  $\tau_{\infty}:=\lim_{u\to\infty}\tau_u$ unless otherwise stated.

 The L\'evy shifts of a path $\omega$ at time $t$ are introduced as follows.  
 If $\omega:[0,\zeta)\to \mathbb{R}^d$, where $\zeta\in [0,\infty]$, $d\in \mathbb{N}$ and  $t\in  [0,\zeta)$, then we write $\Delta_t\omega:=([0,\zeta-t)\ni s\mapsto \omega(t+s)-\omega(t))$. Similarly, if $\omega:[0,\infty)\to [0,\infty]$ is $\uparrow$,  $t\in [0,\infty)$ and $\omega(t)<\infty$, then we put $\Delta_t\omega:=([0,\infty)\ni s\mapsto \omega(t+s)-\omega(t))$.
 
\subsection{Article structure} The organisation of the remainder of this paper is as follows. Section~\ref{section:regenerative} formally delineates the notion of a regenerative time change and develops some basic theory for them.  Section~\ref{section:main} is dedicated to establishing our chief result. In Section~\ref{section:comments} we discuss a little more Monroe's limit embeddings. Appendix~\ref{appendix:a} contains  a proposition of a more general flavour that we appeal to in the main body of the text.
\section{Regenerative time changes}\label{section:regenerative}
Let $B$ be a  Brownian motion under a probability $\PP$ in a filtration $\FF$ satisfying the usual assumptions. We consider the triplet $(B,\PP,\FF)$ as fixed throughout unless otherwise made clear.
\begin{definition}\label{definition:regen-time-change}
By a time change (in $\FF$) we intend a $\uparrow$ c\`ad family $\tau=(\tau_u)_{u\in [0,\infty)}$ of $\FF$-stopping times, excluding the trivial cases when $\tau\equiv \infty$ a.s. or $\tau\equiv 0$ a.s. The (law of the) process $B_\tau$, defined on the temporal interval $[0,\tau^\leftarrow_{\infty})$, is then said to be embedded by $\tau$.  We say such $\tau$ is regenerative (for $B$ in $\FF$) if  $(\Delta_u\tau,\Delta_{\tau_u}B)$ on $\{\tau_u<\infty\}$ is independent of $\FF_{\tau_u}$ and has the same distribution as $(\tau,B)$. In case $\tau$  is measurable w.r.t. the completion of $\sigma(B)$ we refer to it  as being in the natural filtration.
\end{definition}
Plainly, a deterministic rescaling $(\tau_{\alpha u})_{u\in [0,\infty)}$ of a time change $\tau$, $\alpha\in (0,\infty)$, is a time change, which is respectively regenerative or in the natural filtration according as $\tau$ is so.  Notice also that the lifetime of the embedded process $B_\tau$ is $\tau^\leftarrow_{\infty}=\inf\{u\in [0,\infty):\tau_u=\infty\}$.  Some further remarks are in order. 

\begin{remark}
If a  time change $\tau$  is measurable w.r.t. the completion of $\sigma(B)$, then for any given $u$ and $t$ from $ [0,\infty)$ we can take  a measurable map $H$ for which $\mathbbm{1}_{\{\tau_u\leq t\}}=H(B\vert_{[0,t]},\Delta_tB)$ a.s. and compute $\mathbbm{1}_{\{\tau_u\leq t\}}=\PP(\tau_u\leq t\vert \FF_t)=\PP[H(B\vert_{[0,t]},\Delta_tB)\vert\FF_t]=\PP[H(\cdot,\Delta_tB)]\circ B\vert_{[0,t]}$ (last equality $\because$ $B\vert_{[0,t]}$ is $\FF_t$-measurable, while $\Delta_tB$ is independent of $\FF_t$), which  means that each $\tau_u$ is a stopping time of the natural filtration of $B$: the terminology is consistent.  When we qualify a time change $\tau$ as being  ``in the natural filtration'' it does not automatically force the fixed $\FF$ to be the natural filtration of $B$, though a  regenerative time change (for $B$ in $\FF$) that is in the natural filtration is in fact also a  regenerative time change  for $B$ in the natural filtration of $B$. 
\end{remark}
\begin{remark}
 The regenerative property at time zero of a time change $\tau$ together with the fact that $\PP(\tau_0<\infty)>0$ ($\because$ $\tau$ is $\uparrow $ and $\tau\equiv \infty$ a.s. is precluded) implies that $\tau_0=0$ a.s. Further, for $u\in [0,\infty)$, $(\Delta_u\tau,\Delta_u B_\tau)=(\Delta_u\tau,(\Delta_{\tau_u}B)_{\Delta_u\tau})$ on $\{\tau_u<\infty\}=\{u<\tau_\infty^\leftarrow\}$, so that, if $\tau$ is regenerative:  by the strong Markov property of $B$, $(\tau,B_\tau)$ is a possibly killed bivariate L\'evy process in $\FF_\tau$, whose first component is a possibly killed subordinator (cemetery: $\infty$); in particular, since $\tau\equiv 0$ a.s. is disallowed, $\tau_\infty=\infty$ a.s. and henceforth we then (re)interpret $\tau_\infty:=\infty$ (with certainty, not just a.s.). 
\end{remark}
\begin{remark}
 If the time change $\tau$ is in the natural filtration, then there exists a $\WW$-a.s. unique time change $\tilde \tau$ in the natural filtration of the canonical process of $\mathbb{W}$ such that $\tau=\tilde\tau(B)$ a.s., whence, if $\tau$ is regenerative, $\Delta_u\tau=\tilde\tau(\Delta_{\tau_u}B)$ a.s. on $\{\tau_u<\infty\}$ for all $u\in [0,\infty)$. We refer to such a  $\tilde\tau$ as  the generating map for $\tau$. Conversely, for the coordinate process under the probability $\WW$ a  time change $\tilde\tau$ in its  natural filtration is regenerative  iff $\Delta_u\tilde\tau= \tilde\tau(\Delta_{\tilde\tau_u})$ a.s.-$\WW$ on $\{\tilde\tau_u<\infty\}$ for all $u\in [0,\infty)$,  in which case $\tilde\tau(B)$ is a regenerative time change for $B$ in $\FF$, which is also in the natural filtration of $B$.
 \end{remark}
 
 As we have mentioned already in the Introduction,  a regenerative time change is closely related  to the notion of wide sense subordination of  \cite{simon}.  More precisely, if $\tau$ is a (finite) regenerative time change, then the  semigroup of $B_\tau$ is subordinate to the semigroup of $B$ in the wide sense \cite[Definition~2]{simon}. The evident would-be converse to this is not quite true, indeed  \cite[Definition~2]{simon} subsumes the classical time change by an independent subordinator (Bochner subordination) \cite{bochner1,bochner2} \cite[Section~30]{sato} in complete generality, while Definition~\ref{definition:regen-time-change} precludes the possibility that $\tau$ is (possibly killed) compound Poisson, as we will see in Proposition~\ref{proposition:subo-not-ccp}. The subtle difference lies in that whereas we ask for regeneration relative to the ambient filtration $\FF$, \cite[Definition~2]{simon} does so only  in a minimal distributional sense (independence of $(\Delta_u\tau,\Delta_{\tau_u}B)$ from $(\tau\vert_{[0,u]},B^{\tau_u})$ for $u\in [0,\infty)$). We may also mention here that the notion of \cite[Definition~2]{simon} allows  the semigroup of Brownian motion to be another convolution semigroup (similarly we too could just as well have considered regenerative time changes for L\'evy processes, not just for  Brownian motion).   At this level of generality \cite[Theorem on p.~455]{simon} then characterizes when one transient convolution semigroup (with infinite lifetime) is wide sense subordinated to another.

\begin{example}\label{example:simplest}
Besides the pure drifts, i.e. the deterministic rescalings $\tau\equiv \alpha\mathrm{id}_{[0,\infty)}$ (a.s.) for $\alpha\in (0,\infty)$, embedding (by Brownian scaling) multiples of Brownian motion, the simplest examples of a regenerative time change in the natural filtration are surely the first passage processes $\tau^\pm$ of $B$, $\tau_u^\pm:=\inf\{t\in[0,\infty):\pm B_t\geq  u\}$ for $u\in [0,\infty)$, embedding the unit positive and negative drifts.
\end{example}

A regenerative time change $\tau$ must in fact be $\uparrow\uparrow$ a.s. on $[0,\tau^\leftarrow_\infty)$, which follows from, and is indeed equivalent to the next observation.
\begin{proposition}\label{proposition:subo-not-ccp}
Let $\tau$ be a regenerative time change. Then the subordinator $\tau$ cannot be possibly killed compound Poisson.
\end{proposition}
\begin{proof}
Suppose \emph{per absurdum} that $\tau$ is possibly killed compound Poisson. The first jump time $J$ of $\tau$ is  $\FF_0$-measurable, since  $\{J>u\}\overset{\text{a.s.}}{=}\{\tau_u=0\}\in \FF_0$ for all $u\in [0,\infty)$. But by the regenerative property at time $0$ and since $\tau_0=0$ a.s. we have that  $\tau\overset{\text{a.s.}}{=}\Delta_0\tau$ is independent of $\FF_{\tau_0}=\FF_0$,  and so $J$ (being a measurable function of $\tau$) is also independent of $\FF_0$. Therefore $J$ must be degenerate, but it is not (in the possibly killed compound Poisson case it would have to be  distributed exponentially since $\tau\equiv 0$ a.s. is precluded).
\end{proof}
The regenerative property of a time change extends to stopping times in the following precise sense.
\begin{proposition}\label{proposition:regen-st}
Let $\tau$ be a regenerative time change. Then, for all $\FF_\tau$-stopping times $M$, $\tau_M$ is an $\FF$-stopping time and $(\Delta_M\tau,\Delta_{\tau_M}B)$ on $\{\tau_M<\infty\}$ is independent of $\FF_{\tau_M}$ and has the same distribution as $(\tau,B)$. If in addition $\tau$ is in the  natural filtration with generating map $\tilde\tau$, then $\Delta_M\tau=\tilde\tau(\Delta_{\tau_M}B)$ a.s. on $\{\tau_M<\infty\}$.
\end{proposition}
\begin{proof}
For $M$ taking on only countably many values this is straightforward to check: setting $U:=\text{range}(M)\backslash \{\infty\}$, $$\{\tau_M\leq t\}=\cup_{u\in U} \underbrace{\{M=u\}}_{\in \FF_{\tau_u}}\cap \{\tau_u\leq t\}\in \FF_{t},\quad t\in [0,\infty);$$ and, for all measurable bounded $G$, all $A\in \FF_{\tau_M}$, 
\begin{align*}
&\PP[G(\Delta_M\tau,\Delta_{\tau_M}B);A\cap \{\tau_M<\infty\}]=\sum_{u\in U}\PP[G(\Delta_u\tau,\Delta_{\tau_u}B);\overbrace{A\cap \{M=u\}}^{\in \FF_{\tau_u}}\cap \{\tau_u<\infty\}]\\
&=\sum_{u\in U}\PP[G(\tau,B)]\PP(A\cap \{M=u\}\cap \{\tau_u<\infty\})=\PP[G(\tau,B)]\PP(A\cap \{\tau_M<\infty\}).
\end{align*}
 For the general case, let $(M_n)_{n\in \mathbb{N}}$ be a sequence of $\FF_\tau$-stopping times, each taking on only countably many values, $\downarrow M$ and such that $\{M_n<\infty\}=\{M<\infty\}$ for all $n\in \mathbb{N}$ (which exists). Since each $\tau_{M_n}$, $n\in \mathbb{N}$, is an $\FF$-stopping time, so is, by right-continuity and $\uparrow$ of $\tau$ and $\FF$, $\tau_M=\lim_{n\to\infty}\tau_{M_n}$ an $\FF$-stopping time. Besides, the pairs $(\Delta_{M_n}\tau,\Delta_{\tau_{M_n}}B)$ have, by the strong Markov property of Brownian motion and what has already been argued, all the same law on $\{\tau_{M_n}<\infty\}$ (that of $(\tau,B)$), and they converge to $(\Delta_M\tau,\Delta_{\tau_M}B)$ pathwise on $\{\tau_M<\infty\}$, therefore in law. We deduce that the pair $(\Delta_M\tau,\Delta_{\tau_M}B)$  on $\{\tau_M<\infty\}$ has also the law of $(\tau,B)$. Besides, each $(\Delta_{M_n}\tau,\Delta_{\tau_{M_n}}B)$, $n\in \mathbb{N}$, is on $\{\tau_{M_n}<\infty\}$ independent of $\FF_{\tau_{M_n}}\supset \FF_{\tau_M}$, therefore so is the pathwise limit  $(\Delta_M\tau,\Delta_{\tau_M}B)$ on $\{\tau_M<\infty\}$ independent of $\FF_{\tau_M}$. The last statement is now immediate.
\end{proof}

As we shall show presently, regenerative time changes are in a one-to-one and onto correspondence with a class of adapted $\uparrow$ continuous processes having a certain renewal property that we now introduce. These in turn are just the local times of  subsets of the halfline that are regenerative relative to the L\'evy shifts.

\begin{definition}
By a L\'evy additive clock (of $B$ in $\FF$) we mean a $\uparrow$ c\`ad $\FF$-adapted nonnegative process $A$, finite-valued a.s., not identically zero a.s., continuous a.s., and  such that the following regenerative property holds true: $(\Delta_{A^\leftarrow_u}A,\Delta_{A^\leftarrow_u}B)$ on $\{A^\leftarrow_u<\infty\}$ is independent of $\FF_{A^\leftarrow_u}$ and has the same distribution as $(A,B)$ for all $u\in [0,\infty)$. In case $A$ is adapted to the natural filtration of $B$ we refer to $A$  as being in the natural filtration.
\end{definition}
\begin{remark}
By the regenerative property at time zero, the a.s. continuity and as $A\equiv 0$ a.s. is precluded (so that $\PP(A^\leftarrow_0<\infty)>0$), a L\'evy additive clock $A$ automatically vanishes at zero and increases immediately a.s. 
\end{remark}
\begin{remark}
If the L\'evy additive clock $A$ is in the natural filtration, then there is a $\WW$-a.s. unique L\'evy additive clock $\tilde A$ of the canonical process under $\mathbb{W}$ in its natural filtration such that $\Delta_{A^\leftarrow_u} A=\tilde A(\Delta_{A^\leftarrow_u}B)$ a.s. on $\{A^\leftarrow_u<\infty\}$  for all $u\in [0,\infty)$. Conversely, in the natural filtration of the canonical process under $\WW$, the regenerative property of a L\'evy additive clock $\tilde A$ means that  $\Delta_{\tilde A^\leftarrow_u} \tilde A=\tilde A(\Delta_{\tilde A^\leftarrow_u})$ a.s. on $\{\tilde A^\leftarrow_u<\infty\}$  for all $u\in [0,\infty)$, in which case $\tilde A(B)$ is a L\'evy additive clock of $B$ in $\FF$, which is also in the natural filtration. 
\end{remark}
The preceding remark explains the ``additive'' in the naming ``L\'evy additive clock'', indeed the notion is reminiscent of that of a continuous additive functional, but replacing the Markovian shifts with the L\'evy ones and insisting on the additivity property  only at points of ``first right increase''. 
\begin{definition}
A subset $R$ of $[0,\infty)$ is said to be L\'evy regenerative (for $B$ in $\FF$) if $R$ is a closed $\FF$-progressive set such that, setting $D_t:=\inf (R\cap (t,\infty))$ for $t\in [0,\infty)$, one has  $\PP(D_0=0)>0$ and $R$ renews itself in  that $((R\cap [D_t,\infty))-D_t,\Delta_{D_t}B)$ on $\{D_t<\infty\}$ is independent of $\FF_{D_t}$ and has the same law as $(R,B)$ for all $t\in [0,\infty)$. In case $R$ is progressive in the natural filtration of $B$ we refer to $R$  as being in the natural filtration.
\end{definition}
Here closed subsets of $[0,\infty)$ are viewed as having the measurable structure of the Borel $\sigma$-field for the Matheron topology, see e.g. \cite[beginning of Section~3]{fitzsimmons1985intersections}.
\begin{remark}By the renewal property at time zero, as $\PP(D_0=0)>0$ and since $R$ is closed, we have automatically $\PP(0\in R,D_0=0)=1$ for any L\'evy regenerative set $R$. In the usual manner the renewal property extends to every $\FF$-stopping time $S$:  with the interpretation $D_\infty:=\infty$, $D_S$ is an $\FF$-stopping time and $((R\cap [D_S,\infty))-D_S,\Delta_{D_S}B)$ on $\{D_S<\infty\}$ is independent of $\FF_{D_S}$ and has the same law as $(R,B)$. 
\end{remark}
The concept of a L\'evy regenerative set is basically that of a strong Markov set of \cite[Eq.~(0.1)]{fitzsimmons1985intersections}, cf. also \cite[Section~2]{HoffmannJorgensen1969}, with the L\'evy shifts as the shift operators, albeit our formulation is purely distributional (up to the intervention of the filtration) and does not require the action of the shifts on the sample space.

\begin{proposition}\label{proposition:clock-emebedding}
The following are equivalent.
\begin{enumerate}[(i)]
\item\label{proposition:clock-emebedding:i} $\tau$ is a regenerative time change  (resp. in the natural filtration).
\item\label{proposition:clock-emebedding:ii}  $\tau=A^\leftarrow$ for a L\'evy additive clock $A$  (resp. in the natural filtration). 
\item\label{proposition:clock-emebedding:iii} $\tau=L^\leftarrow$ for a local time $L$ of a L\'evy regenerative set $R$ (resp. in the natural filtration).
\end{enumerate}
In that case, a.s., $R=\text{closure}(\{\tau_{u}:u\in [0,\tau^\leftarrow_{\infty})\})$, which is a perfect set, and $A=\tau^\leftarrow=L$. Furthermore, if $S$ is an $\FF$-stopping time taking its values in the points of $R$ that are not isolated on the right a.s., then  $((R\cap [S,\infty))-S,\Delta_{S}B)$ on $\{S<\infty\}$ is independent of $\FF_{S}$ and has the same law as $(R,B)$, and also $(\Delta_{S}A,\Delta_{S}B)$ on $\{S<\infty\}$ is independent of $\FF_{S}$ and has the same distribution as $(A,B)$. Finally, the local time $L$ of $R$ is unique a.s. up to a multiplicative constant.
\end{proposition}
\begin{proof}
Basically this is straightforward from the definitions, the remarks made above following them, Propositions~\ref{proposition:subo-not-ccp}-\ref{proposition:regen-st} and  the characterization of regenerative sets on the halfline as ranges of subordinators \cite[Theorem~2.1]{Bertoin1999}. We spell out explicitly only the following points. First, for a regenerative time change $\tau$ in $\FF$ and for $t\in [0,\infty)$, $\tau_{\tau^\leftarrow_t}=\inf((\text{closure of the range of }\tau)\cap (t,\infty))$. Second,  the local time $L$ of a regenerative set $R$ is a  measurable transformation $\tilde L$ of $R$ for which $\Delta_{L^\leftarrow_u} L=\tilde L((R\cap [L^\leftarrow_u,\infty))-L^\leftarrow_u)$  a.s. on $\{L^\leftarrow_u<\infty\}$ for all $u\in [0,\infty)$ (see e.g. the discussion concerning expressions for the local time $L$ following Theorem~2.1 in \cite{Bertoin1999}), also $D_{L^\leftarrow_u}=L^\leftarrow_u$ a.s., where $D_t:=\inf (R\cap (t,\infty))$ for $t\in [0,\infty)$. Third, if $S$ is as specified, then $D_S=S$ a.s.
\end{proof}
A continuous local time at zero of a pathwise unique strong solution to an SDE has then the right additive property that makes its inverse a regenerative time change in the natural filtration. Formally: 

\begin{corollary}\label{ecample:inverse-local-time}
 Suppose $X$ is a pathwise unique strong solution to the SDE $X=\sigma(X)\cdot B+\mu(X)\cdot \leb$, where $\sigma$, $\mu$ are measurable maps, and that $0$ is regular for $X$. Then the inverse  local time of the L\'evy regenerative set $\{X=0\}$ (unique a.s. up to a deterministic rescaling) is a regenerative time change in the natural filtration. 
\end{corollary}
\begin{proof}
By the pathwise uniqueness, for any stopping time $T$ taking its values in the zero set of $X$, $X_{T+\cdot}=\tilde X(\Delta_T B)$ a.s. on $\{T<\infty\}$ for the same measurable $\WW$-a.s. unique $\tilde X$ for which $X=\tilde X(B)$ a.s.  Consequently, the zero set of $X$ is L\'evy regenerative and is in the natural filtration. It remains to apply Proposition~\ref{proposition:clock-emebedding}. 
\end{proof}

\begin{example}\label{example:inverse-zero}
A rather trivial instance of the preceding is the inverse local time at zero of $B$, which embeds the zero process. A less obvious one is the inverse local time at zero of $(B_t-t)_{t\in [0,\infty)}$, which is a killed subordinator embedding itself (for a suitable normalization of the local time, the Laplace exponent $\Phi$ of its inverse is given by $\Phi(\alpha)=\sqrt{2\alpha+1}$ for $\alpha\in [0,\infty)$ \cite[Eq.~4.0.1]{salminen}).
\end{example}

\begin{example} 
The squared Bessel SDE of dimension $\delta\in (0,2)$, $X=2\sqrt{X}\cdot B+\delta\cdot \leb$, admits a pathwise unique strong solution $X$ for which $0$ is regular, instantaneous and recurrent.  Let $\tau=L^\leftarrow$ be the right-continuous inverse of the local time $L$ of $\{X=0\}$ (note $L$ is not the semimartingale local time of $X$ at zero, which, in fact, vanishes a.s.). Brownian scaling shows that $\tau$ is $\frac{\alpha}{2}$-stable and that $B_\tau$ is $\alpha$-stable, where $\alpha:=2-\delta$.  Set  $Y:=\sqrt{X}$ for the Bessel process of dimension $\delta$.
\begin{itemize}[leftmargin=*]
\item Case $\delta\in (1,2)$, i.e. $\alpha\in (0,1)$.  Here $Y=B+\frac{\delta-1}{2}Y^{-1}\cdot \leb$ a.s., hence $Y_t-Y_s\geq B_t-B_s$ a.s. for all $s\leq t$ from $[0,\infty)$, and  therefore $B_{\tau_u}-B_{\tau_v}\leq 0$ a.s. for $u\geq v$ from $[0,\infty)$. Thus $B_\tau$ is the negative of an $\alpha$-stable subordinator.
\item Case $\delta=1$, i.e. $\alpha=1$.  Now $Y= B-\underline{B}$ a.s., $L=-\underline{B}$ a.s. up to a multiplicative constant, $\tau=\tau^-$ a.s. up to deterministic rescaling and $B_\tau$ is a negative drift.
\item Case $\delta\in (0,1)$, i.e. $\alpha\in (1,2)$. From \cite[Eq.~(1.2)]{Bertoin1990} we have that $Y=B+\frac{\delta-1}{2}\int_0^\infty a^{\delta-2}(L^a-L^0)\dd a$ a.s., $(L^a)_{a\in [0,\infty)}$ being the local times of $Y$. As $\int_0^\infty a^{\delta-2}(L^a-L^0)\dd a$ is $\uparrow$ a.s. off $\{X=0\}$ an analogous comparison argument  as in the previous case shows that $B_\tau$ has only positive jumps a.s. (but isn't $\uparrow$ a.s.), hence is a spectrally positive $\alpha$-stable process.
\end{itemize}
\end{example}

\section{Non-embeddability of L\'evy processes having a proper Brownian component}\label{section:main}
As announced in the Introduction, we would show that a regenerative time change in the natural filtration can only either be a pure drift (which qualification let us stress includes the requirement that there is no killing) or have no drift.
\begin{proposition}\label{proposition:must-have-tero-drift}
If $\tau$ is a  regenerative time change in the natural filtration that is not a pure drift, then it has zero drift. 
\end{proposition}
\begin{proof}
 Suppose \emph{per absurdum} that the drift of $\tau$ is strictly positive and then (by deterministic reparametrization if necessary) that it is unity. 
 
Denote by $\tilde\tau$ the generating function of $\tau$ and set $R:=\text{closure}(\{\tau_{u}:u\in [0,\tau^\leftarrow_{\infty})\})$. We may and do assume  that $\tilde\tau_0=0$  and (by Proposition~\ref{proposition:subo-not-ccp}) that $\tilde\tau$ is $\uparrow\uparrow$ on $[0,\tilde\tau^\leftarrow_{\infty})$, both of these with certainty (not just a.s.). Under the probability $\QQ$ on the canonical space of continuous $\mathbb{R}^2$-valued real paths vanishing at zero, let the coordinate process $W=(W^1,W^2)$ be a bivariate Brownian motion with covariation $p\in (-1,1)$ (so, $\QQ[W^1_tW^2_s]=p(s\land t)$ for $\{s,t\}\subset [0,\infty)$), $\GG$ its natural filtration. For $i\in \{1,2\}$ we introduce $\tau^i:=\tilde\tau(W^i)$ that is a regenerative time change in $\GG$ for the Brownian motion $W^i$, $A^i:=(\tau^i)^\leftarrow$ which is $\GG$-adapted,  and $$G^i_t:=\sup (R^i\cap [0,t]),\quad t\in [0,\infty),$$ where $$R^i:=\text{closure}(\{\tau^i_{u}:u\in [0,A^i_{\infty})\})=[0,\infty)\backslash \{t\in [0,\infty):G^i_t<t\},$$ noticing that $R^i$ is $\GG$-optional -- therefore in fact $\GG$-predictable (since $\GG$ is Brownian) -- as $G^i$ is right-continuous $\GG$-adapted, and that, by \cite[Proposition~1.8]{Bertoin1999}, $A^i=\mathbbm{1}_{R^i}\cdot \leb$ a.s. Set  $\hat A:=\mathbbm{1}_{R^1\cap R^2}\cdot\leb$, which is a continuous nonnegative finite-valued $\GG$-adapted process vanishing at zero. Also, $\hat A$ is positive immediately a.s., since \cite[Proposition~1.7]{Bertoin1999} $\lim_{t\downarrow 0}\QQ(t\in R^i)=1$, $i\in \{1,2\}$, then apply Tonelli's theorem to see that $\lim_{t\downarrow 0}\frac{\QQ[\hat A_t]}{t}=1$.  Denoting by $\hat R\subset R^1\cap R^2$ the complement of the maximal open intervals of constancy of $\hat A$ and setting $\hat \tau:=\hat A^\leftarrow$, which is a time change in $\GG$, we find that $\hat A=\mathbbm{1}_{\hat R}\cdot \leb$, but also $\hat R=\text{closure}(\{\hat \tau_{u}:u\in [0,\hat A_{\infty})\})$.

Now let $u\in [0,\infty)$. For $i\in \{1,2\}$, $A^i_{\hat\tau_u}$, with the interpretation $A^i_\infty:=\infty$, is a $\GG_{\tau^i}$-stopping time and $\tau^i_{A^i_{\hat\tau_u}}=\hat\tau_u$  on $\{\hat\tau_u<\infty\}$. The regenerative property of the $\tau^i$ from Proposition~\ref{proposition:regen-st} therefore implies that $\Delta_{A^i_{\hat\tau_u}}\tau^i=\tilde\tau(\Delta_{\hat\tau_u}W^i)$, $i\in \{1,2\}$, whence $\Delta_{\hat\tau_u}\hat A=\hat A(\Delta_{\hat \tau_u}W)$ a.s. on $\{\hat \tau_u<\infty\}$.  In turn,  by the strong Markov property of $W$,   this means  that $\hat\tau$ is a possibly killed subordinator in $\GG_{\hat\tau}$. Since $\hat\tau^\leftarrow=\hat A=\mathbbm{1}_{\hat R}\cdot\leb$  we get from \cite[Proposition~1.8]{Bertoin1999} that $\hat\tau$ has unit drift. By the same argument as for the $R^i$, $i\in \{1,2\}$, we have also that $\hat R$ is $\GG$-predictable.  

Fix next a $\lambda\in (0,\infty)$. Our goal is to establish that $\QQ\left[\int_0^\infty e^{-\lambda t}\mathbbm{1}_{\hat R}(t)\dd t\right]=\frac{1}{\hat\Phi(\lambda)}$ (for the equality see \cite[Section~1.3, esp. Proposition~1.7]{Bertoin1999}), where $\hat \Phi$ is the Laplace exponent of $\hat\tau$, is bounded uniformly in $p\in (-1,1)$ away from $\PP\left[\int_0^\infty e^{-\lambda t}\mathbbm{1}_{R}(t)\dd t\right]=\frac{1}{\Phi(\lambda)}$, where $\Phi$ is the Laplace exponent of $\tau$.  This will be a contradiction since, as $p\uparrow 1$, $\mathbbm{1}_{\{t\in R^1\}}-\mathbbm{1}_{\{t\in R^2\}}\to 0$ in $\LLL^1(\QQ)$ for all $t\in [0,\infty)$\footnote{Indeed $F(W^1)\to F(W^2)$ in $\LLL^1(\QQ)$ for all $F\in \LLL^1(\WW)$, which we see first for bounded continuous $F$ depending on finitely many coordinates, then extend e.g. via functional monotone class.} and so $\QQ\left[\int_0^\infty e^{-\lambda t}\mathbbm{1}_{\hat R}(t)\dd t\right]$ should tend to $\PP\left[\int_0^\infty e^{-\lambda t}\mathbbm{1}_{R}(t)\dd t\right]$. Now, we can express  $\Phi(\lambda)=\lambda(1+\int_0^\infty e^{-\lambda x}\nu(x,\infty]\dd x)$, where $\nu$ is the L\'evy measure of $\tau$ and likewise $\hat \Phi(\lambda)=\lambda(1+\int_0^\infty e^{-\lambda x}\hat \nu(x,\infty]\dd x)$, where $\hat \nu$ is the L\'evy measure of $\hat\tau$ (we subsume killing as a mass at infinity of the L\'evy measures). As $\nu\ne 0$ (we assume $\tau$ is not a pure drift) it will certainly be enough therefore to demonstrate that  $\hat\nu (x,\infty]\geq 2\nu(x,\infty]$ for all $x\in (0,\infty)$, which is what we proceed to do.

By \cite[Proposition~2]{Beghdadi1999}, for all $t\in (0,\infty)$,  $\QQ(G^1_t=G^2_t<t)=0$ (consider e.g. the random variables $\tilde G^i_t:=G^i_t\mathbbm{1}_{\{G^i_t<t\}}+(W^i_{t+1}-W^i_t)\mathbbm{1}_{\{G^i_t=t\}}$, $i\in \{1,2\}$, that have diffuse law). By rational exhaustion it follows that 
 \begin{equation}\label{no-common-gaps}
\text{$R^1$ and $R^2$ do not have gaps with common left-hand endpoint a.s.}
 \end{equation}
 
Let now $x\in (0,\infty)$ and denote by $N^1_u$ the number of jumps of $\tau^1$ on $(0,u]$ that strictly exceed $x$ in size. The process $M^1:=(N^1_{u}-\nu(x,\infty](u \land A_{\infty}^1))_{u\in [0,\infty)}$ is a martingale in $\GG_{\tau^1}$ (stopped at the lifetime of $\tau^1$ \cite[Proposition~1.3]{Bertoin1999}) and hence, by optional sampling, $M^1_{A^1}$ is a martingale in $\GG_{\tau^1_{A^1}}$. The random set $\hat R$ is predictable in $\GG$, therefore in $\GG_{\tau^1_{A^1}}$ (since the latter contains $\GG$). We deduce that $\mathbbm{1}_{\hat R}\cdot M^1_{A^1}$ is a martingale and hence, on taking its expectation at $t\in [0,\infty)$, that the expected number of gaps of $R^1$ of length strictly exceeding $x$, whose left end-points belong to $(0,t]\cap \hat R\subset (0,t]\cap R^2$, is equal to $\nu(x,\infty]\QQ[(\mathbbm{1}_{\hat R}\cdot A^1)_t]=\nu(x,\infty]\QQ[\hat A_t]$. Exchanging the roles of $\tau^1$ and $\tau^2$ and taking the sum we see from  \eqref{no-common-gaps} that the expected number of gaps of $\hat R$ of length strictly exceeding $x$ whose left end-points belong to $(0,t]$ is at least $2\nu(x,\infty]\QQ[\hat A_t]$. However, by the analogous martingale $\hat M$ for $\hat\tau$, the expected number of gaps of  $\hat R$ of length strictly exceeding $x$ whose left end-points belong to $(0,t]$ is $\hat\nu (x,\infty]\QQ[\hat A_t]$. Therefore $\hat\nu (x,\infty]\geq 2\nu(x,\infty]$.
\end{proof}
With the preceding proposition in hand we are  in a position to establish our main result.
\begin{theorem}\label{thm:main}
There is no regenerative time change $\tau$ in the natural filtration embedding a possibly killed L\'evy process with a non-zero Brownian component that is not a.s. just a deterministic rescaling, i.e. that is not such that $\tau=\alpha\mathrm{id}_{[0,\infty)}$ a.s. for some $\alpha\in (0,\infty)$.
\end{theorem}
\begin{proof}
Suppose $\tau$ is  a  regenerative time change in the natural filtration embedding   a possibly killed L\'evy process with a non-zero Brownian component.   Fix an arbitrary $n\in (0,\infty)$. Applying Proposition~\ref{key-lemma} with  $S:=B$, $\gamma:=\tau\land n$, $\HH:=\FF=$ the natural filtration of $B$,  we find that $B_{\tau\land n}$ is a  semimartingale in $\FF_{\tau\land n}$ with continuous part of its quadratic variation equal to $(\mathbbm{1}_R\cdot \leb)_{\tau\land n}$ a.s., where $R$ is the closure of the range of $\tau$. Since $B_\tau$ has a Brownian component  we must have  $\leb(R)>0$ a.s. (see \cite[p.~66]{protter} for the quadratic variation of a L\'evy process) and therefore \cite[Proposition~1.8]{Bertoin1999}  $\tau$ has a non-zero drift. By Proposition~\ref{proposition:must-have-tero-drift} $\tau$ must  then be a pure drift.
 \end{proof}
 
 \begin{corollary}
  Up to a.s. equality the only regenerative time change $\tau$ in the natural filtration embedding a Brownian motion is $\tau=\mathrm{id}_{[0,\infty)}$.\qed
 \end{corollary}
Dropping for a moment the meaning attached to $B$ at the beginning of Section~\ref{section:regenerative} as a fixed Brownian motion in $\FF$, consider the generalization of  \eqref{sde-system'} to  skew sticky Brownian motion, namely,   the SDE
\begin{align}
X=\mathbbm{1}_{\{X\ne 0\}}\cdot B+c\mathbbm{1}_{\{X=0\}}\cdot\leb,\quad
L^0=\theta  \mathbbm{1}_{\{X=0\}}\cdot \leb,\label{sde-system}
\end{align}
for  a Brownian motion $B$ in a filtration $\FF$ and  a continuous $\FF$-adapted process $X$  with symmetric semimartingale local time  $L^0$ at zero,  $\theta\in (0,\infty)$ and $c\in \mathbb{R}\backslash \{0\}$ being parameters satisfying $\theta\geq \vert c\vert$  \cite{zhang2021some,Touhami2021}.   The case when $c=0$ would, ceteris paribus, correspond to   two-sided sticky Brownian motions \cite{can,Engelbert02112014,Bass2013AStochastic} but holds no interest for us.  For $c=\pm \theta$ the  $\pm [0,\infty)$-valued $X$  are the usual (reflecting) sticky Brownian motions \eqref{sde-system'} and their negatives. See also \cite{Touhami2026Wiener} for the  skew sticky Tanaka SDE, which  is related to \eqref{sde-system} via the transformation $(B,X)\leftrightarrow (\mathrm{sgn}(X)\cdot B,X)$, and we may mention \cite{KaratzasShiryaevShkolnikov2011} for the one-sided Tanaka SDE with drift.

It is known \cite[Corollary~3.8]{Touhami2021} that for a solution to \eqref{sde-system} $A:= \mathbbm{1}_{\{X=0\}}\cdot\leb$  satisfies $A_\infty=\infty$ (a.s.). Then define $\tau$ as the right-continuous inverse of $A$. Verbatim as for \eqref{sde-system'} we find that   $W:=(\mathbbm{1}_{\{X=  0\}}\cdot B)_\tau$ is a Brownian motion and $B_\tau$ a Brownian motion with drift $-c$. Unlike for \eqref{sde-system'},  we are not  aware of a statement in the literature establishing that \eqref{sde-system} admits no strong solution (for $\theta>\vert c\vert$).  But we can provide a ``cheap'' proof of this fact by applying Theorem~\ref{thm:main}. 

\begin{proposition}\label{lemma:uniquneess}
There is uniqueness in law  of the pair $(X,B)$, solution to \eqref{sde-system}.
\end{proposition}
\begin{proof}
Set $W':=(\mathbbm{1}_{\{X\ne  0\}}\cdot B)_{\tau'}$, where $\tau':={A'}^\leftarrow$ with $A':= \mathbbm{1}_{\{X\ne 0\}}\cdot \leb$ for which we may assume that $A'_t\uparrow\uparrow\infty$ as $t\to\infty$ with certainty (not just a.s.) \cite[proof of Theorem~2.1]{Touhami2021}. By Knight's theorem on orthogonal martingales $W'$ and $W$ are independent Brownian motions. Since $B=X-c \mathbbm{1}_{\{X=0\}}\cdot \leb+W_A$ (a.s.) is determined measurably in terms of $X$ and $W$, the uniqueness in law of the pair $(X,B)$ will follow if we can express $X$ measurably in terms of $W'$. Now, $X':=X_{\tau'}=W'+cA_{\tau'}$ a.s., $L^0_{\tau'}=\theta A_{\tau'}$ being a.s. equal to the symmetric semimartingale local time of $X'$ at zero. This is the SDE for skew Brownian motion $X'$, which we know admits a pathwise unique strong solution \cite{Harrison1981OnSB}. So, $X'$ and $A_{\tau'}$ are both a measurable transformation of $W'$. Also, $A_{\tau'}+1\cdot \leb=A_{\tau'}+A'_{\tau'}=\tau'$, entailing that $\tau'$ and therefore $A'$, finally $X=X'_{A'}$ (a.s.) is measurable for $W'$.
\end{proof}
\begin{corollary}\label{corollary:no-strong}
The skew sticky  Brownian motion SDE \eqref{sde-system} has no strong solution. 
\end{corollary}
\begin{proof}
 Suppose to the contrary. Since by Proposition~\ref{lemma:uniquneess} there is joint uniqueness in law of the solutions to \eqref{sde-system} there is then also  pathwise uniqueness for \eqref{sde-system} (the argument is that of the classical dual to the Yamada-Watanabe theorem \cite{Cherny2002}). In turn, this entails, by a slight adaptation of Corollary~\ref{ecample:inverse-local-time}, that $\tau$ is a regenerative time change in the natural filtration embedding a Brownian motion with non-zero drift, which contradicts Theorem~\ref{thm:main}.
\end{proof}
We should emphasize again that there is no novelty in Corollary~\ref{corollary:no-strong} or Proposition~\ref{lemma:uniquneess} for the (reflecting) sticky Brownian motions ($\vert c\vert=\theta$), but in the two-sided skew case ($\theta>\vert c\vert$) these observations  seem to be original.

In closing this section we bring out another hallmark property of regenerative time changes: splitting before an independent exponential random time. To this end we let $\mathsf{e}$ be an  exponential random time of mean one independent of $\FF_\infty$ and set $\mathsf{e}_\lambda:=\mathsf{e}/\lambda$ for $\lambda\in (0,\infty)$, $\mathsf{e}_0:=\infty$.

\begin{proposition}\label{wh}
Suppose $\FF$ is the natural filtration of $B$ and let $\tau$ be a regenerative time change. Set $G_t:=\sup( \{ \tau_u:u\in [0,\infty)\}\cap [0,t])$ for $t\in [0,\infty)$.
\begin{enumerate}[(i)]
\item\label{wh:i} The process $\epsilon:=\{(u,(\Delta_{\tau_{u-}}B)\vert_{[0,\tau_u-\tau_{u-})}):u\in (0,\infty),\tau_u>\tau_{u-}\}$ is a Poisson point process \cite{ito} in  the filtration $\FF_\tau$ absorbed at the time $\tau^\leftarrow_\infty$. 
\item\label{wh:ii} For all $\lambda\in (0,\infty)$ in general, and also for $\lambda=0$ if $ \PP(\tau^\leftarrow_\infty<\infty)=1$, we have that $(B_{G_{\mathsf{e}_\lambda}-t}-B_{G_{\mathsf{e}_\lambda}})_{t\in [0,G_{\mathsf{e}_\lambda})}$ and $(B_{G_{\mathsf{e}_\lambda}+t}-B_{G_{\mathsf{e}_\lambda}})_{t\in [0,{\mathsf{e}_\lambda}-G_{\mathsf{e}_\lambda})}$ are independent.
\end{enumerate}
\end{proposition}
\begin{proof}
 \ref{wh:i} follows directly from the regenerative property of $\tau$ and the strong Markov  property of $B$. Let us prove \ref{wh:ii}. Recall that according to Proposition~\ref{proposition:subo-not-ccp} $\tau$ is not possibly killed compound Poisson and hence $\tau^\leftarrow$ is continuous a.s., and also that by Proposition~\ref{proposition:must-have-tero-drift} $\tau$ has zero drift. Splitting results for Poisson point processes \cite[Section~3]{greenwood-pitman} then entail that $ \epsilon\vert_{(0,\tau^\leftarrow_{{\mathsf{e}_\lambda}})}$ is independent of the pair $(\epsilon_{\tau^\leftarrow_{\mathsf{e}_\lambda}},\mathsf{e}_\lambda-\tau_{\tau^\leftarrow_{\mathsf{e}_\lambda}-})$.  By Theorem~\ref{thm:main} $B_\tau$ has no Brownian component, whence by the L\'evy-It\^o decomposition all the randomness of $B_\tau$ lies in its jumps. Therefore $(B_{G_{\mathsf{e}_\lambda}-t}-B_{G_{\mathsf{e}_\lambda}})_{t\in [0,G_{\mathsf{e}_\lambda})}$ is measurably expressed in terms of $ \epsilon\vert_{(0,\tau^\leftarrow_{{\mathsf{e}_\lambda}})}$. On the other hand, $\epsilon_{\tau^\leftarrow_{\mathsf{e}_\lambda}}\vert_{\left[0,{\mathsf{e}_\lambda}-\tau_{\tau^\leftarrow_{\mathsf{e}_\lambda}-}\right)}=(B_{G_{\mathsf{e}_\lambda}+t}-B_{G_{\mathsf{e}_\lambda}})_{t\in [0,{\mathsf{e}_\lambda}-G_{\mathsf{e}_\lambda})}$ a.s. 
\end{proof}
The process $\epsilon$ of Proposition~\ref{wh}\ref{wh:i} subsumes as special cases the Poisson point processes  of Brownian excursions  away from zero for $\tau$ the inverse local time at zero of $B$ (cf. Example~\ref{example:inverse-zero}) and away from the running minimum/maximum for $\tau$ the first passage time processes $\tau^\pm$ (cf. Example~\ref{example:simplest}). If one could find $\tau$ that is a.s. finite, $\tau\not\equiv\tau^\pm$ a.s. up to deterministic rescaling, and such that for all $\lambda\in (0,\infty)$ the two  pairs of Proposition~\ref{wh}\ref{wh:ii} are not only independent but   have also the same distribution -- as they do for $\tau=\tau^\pm$, which is part of the conglomerate of  statements surrounding the celebrated Wiener-Hopf factorization --  it would answer to the affirmative the question raised in \cite[Section~3]{vidmar2025} concerning existence of symmetric splitting times for Brownian motion other than the times of minima/maxima.

\section{Further comments  on Monroe's limit embeddings}\label{section:comments}
In Monroe’s construction the one step distributions of a random walk are embedded using randomised stopping times and consequently it is not surprising that we obtain limiting embeddings of a L\'evy process which can involve extra randomisation too. However, we can adjust Monroe’s construction by using a different stopping time for the one step distribution, one which is measurable with respect to the Brownian motion, and then it is a little more intriguing if the limit does not have this same measurability property. To illustrate this, we construct an embedding of Brownian motion with non-zero drift $-c$ as a limit of embedded random walks. Rather than take the one step distribution to be Gaussian, we consider an even more basic construction using simple random walks. 

Let $W$ be a Brownian motion. For an $\epsilon>0$, define $T_0:=0$ and then iteratively $T_{k+1}:=T_k+\inf \{t\in [0,\infty):(t,(\Delta_{T_k}W)_t)\in A\}$ for $k\in \mathbb{N}_0$, where $A:= ([0,\infty)\times \{-\epsilon\}) \cup ([0,V]\times \{\epsilon\})$ and the constant $V\in (0,\infty)$ is chosen so that $\PP( W_{T_1}=-\epsilon)= 1- \PP( W_{T_1}= \epsilon)= \frac{1+ c \epsilon}{2}$. By the invariance principle for triangular arrays the process  $(W_{T_{[ \epsilon^{-2}u]}})_{u\in [0,\infty)}$ converges weakly to Brownian motion with drift $-c$, and it is not too difficult to see that the family $\tau^{(\epsilon)}:=(T_{[ \epsilon^{-2}u]})_{u\in[0,\infty)}$ for $\epsilon>0$ is tight. We moreover expect, but do not formally assert, that  $(W,\tau^{(\epsilon)})$ converges weakly as $\epsilon\downarrow 0$ to the joint law of $(B,\tau)$ as constructed from sticky Brownian motion \eqref{sde-system'} in the Introduction. This convergence in law however cannot be improved to convergence in probability  of $\tau^{(\epsilon)}$ to $\tau^{(0)}$ for a limit embedding $\tau^{(0)}$ defined on the same space as the given $W$. Indeed, if it could, then since each $\tau^{(\epsilon)}$, $\epsilon>0$, is measurable for $W$, so too would the limit $\tau^{(0)}$ be for $W$,  therefore $\tau$ for $B$, and then the sticky Brownian motion $X$ of \eqref{sde-system'}  could be reconstructed from $B$ (cf. proof of Proposition~\ref{lemma:uniquneess}), which is a contradiction. 

More generally, considering weak limits of embeddings  in the natural filtration jointly with the Brownian motion, as above, these limits are in probability if and only if the limiting embedding is also in the natural filtration (the ``only if'' is trivial, for the converse see e.g. \cite[p.~529, second paragraph after Definition~1.1]{SPS_1981__15__529_0}).

\section*{Statement on AI use}
AI tools were not used in the development of the ideas, the mathematical arguments or proofs, or the writing of this paper except as follows. Claude Opus 5.5 assisted  in identifying and establishing Proposition~\ref{key-lemma}, but the final version of the proof is ours. We  asked Claude about the convergence of the stopping times in Section~\ref{section:comments}. We do not  state this  as a formal result. Claude  agreed with  our expectation of the convergence  and provided a draft proof  that we have not included or checked thoroughly. After we  completed writing the paper we asked Claude to review it, which allowed us to fix some minor mathematical errors and add a couple of  references to the existing literature.

\bibliography{Biblio_noise}
\bibliographystyle{plain}

\appendix

\section{Quadratic variation of time-changed continuous semimartingales}\label{appendix:a}
For the next  result we helped ourselves with the AI Claude. We believe it might well be known, but we were unable to locate a reference for in the literature, the usual setting, see e.g. \cite{kobayashi} and the references therein, requiring always that the semimartingale $S$ be constant on the jumps of the time change $\gamma$.
\begin{proposition}\label{key-lemma}
Let $S$ be a  continuous semimartingale in a filtration $\HH$ satisfying the usual assumptions and let $\gamma$ be a finite time change in $\HH$, $\gamma_0=0$. Then $S_\gamma$ is a semimartingale in $\HH_\gamma$ and, denoting by $P$ the closure of the range of $\gamma$, $[S_\gamma]=(\mathbbm{1}_P\cdot [S])_\gamma+\sum_{v\in (0,\cdot]}(S_{\gamma_v}-S_{\gamma_{v-}})^2$ a.s.
\end{proposition}
\begin{proof}
For the fact that $S_\gamma$ is a semimartingale in $\HH_\gamma$ see \cite[Corollary~10.12]{Jacod1979CalculSE}. As for the quadratic variation, we reduce by bilinearity of $[\cdot,\cdot]$, and by the fact that $[X,Y]=\sum_{s\in (0,\cdot]}(\Delta X)_s(\Delta Y)_s$ a.s. for semimartingales $X$ and $Y$ at least one of which is of finite variation on bounded sets, at once to the case when $S$ is a continuous local martingale vanishing at zero. By localization we may further take that $S$ is an $\LLL^2$-bounded $\HH$-martingale, which entails that $\PP[[ S]_\infty]<\infty$.

Let now $J:=[0,\infty)\backslash P=\cup_{n\in \mathbb{N}}J_n$, where $J_n:=\{t\in [0,\infty):t-G_t>\frac{1}{n}\}$ for $n\in  \mathbb{N}$ and $G_t:=\sup (P\cap [0,t])$ for $t\in [0,\infty)$. Since $G=(G_t)_{t\in [0,\infty)}$ is right-continuous adapted, each $J_n$, $n\in \mathbb{N}$, is even optional and certainly it is progressive. As a.s. $\mathbbm{1}_P\cdot S$  is constant either end of the jumps of $\gamma$,  \cite[Theorem~10.17(a)]{Jacod1979CalculSE}  entails that $(\mathbbm{1}_P\cdot S)_{\gamma}$ is a continuous local martingale in $\HH_\gamma$ with $[(\mathbbm{1}_P\cdot S)_{\gamma}]=(\mathbbm{1}_P\cdot [S])_\gamma$ a.s. Writing $S_\gamma=(\mathbbm{1}_P\cdot S)_{\gamma}+(\mathbbm{1}_J\cdot S)_{\gamma}$ a.s., by Kunita-Watanabe and the decomposition of the quadratic variation into a continuous and pure jump part, it remains to check that $[(\mathbbm{1}_J\cdot S)_{\gamma}]^c=0$ a.s. Decomposing further, for $n\in \mathbb{N}$, $(\mathbbm{1}_J\cdot S)_{\gamma}=(\mathbbm{1}_{ J_n}\cdot S)_{\gamma}+(\mathbbm{1}_{J\backslash J_n}\cdot S)_{\gamma}$ a.s. and noting that $(\mathbbm{1}_{J_n}\cdot S)_{\gamma}$ is pure jump with finitely many jumps on bounded intervals so that for sure  $[(\mathbbm{1}_{ J_n}\cdot S)_{\gamma}]^c=0$ a.s., by Kunita-Watanabe (for $[\cdot,\cdot]^c$) it remains to note that   $$ \PP[[(\mathbbm{1}_{J\backslash J_n}\cdot S)_{\gamma}]^c_\infty]\leq \PP[[(\mathbbm{1}_{J\backslash J_n}\cdot S)_{\gamma}]_\infty]=\PP[(\mathbbm{1}_{J\backslash J_n}\cdot S)^2_{\gamma_\infty}]=\PP[(\mathbbm{1}_{J\backslash J_n}\cdot [S])_{\gamma_\infty}]\leq \PP[(\mathbbm{1}_{J\backslash J_n}\cdot [S])_\infty]\to 0$$ as $n\to \infty$ by dominated convergence (it is enough because we get $\lim_{n\to\infty}[(\mathbbm{1}_{J\backslash J_n}\cdot S)_{\gamma}]_\infty^c=0$ in probability, whence a.s. along a subsequence). Here for the equalities in the preceding display  we have appealed to optional sampling on the uniformly integrable martingales $(\mathbbm{1}_{J\backslash J_n}\cdot S)^2-[\mathbbm{1}_{J\backslash J_n}\cdot S]=(\mathbbm{1}_{J\backslash J_n}\cdot S)^2-\mathbbm{1}_{J\backslash J_n}\cdot [S]$ and $(\mathbbm{1}_{J\backslash J_n}\cdot S)^2_{\gamma}-[(\mathbbm{1}_{J\backslash J_n}\cdot S)_{\gamma}]$.
\end{proof}

\end{document}